\documentclass[11pt,reqno]{amsart}
\usepackage[T1]{fontenc}
\usepackage{lmodern}
\usepackage{amsmath,amssymb}
\usepackage{microtype}
\usepackage[hidelinks]{hyperref}
\hypersetup{
  pdftitle={Finite and compactly supported mixtures of multivariate logistic laws},
  pdfauthor={Ziqiang Shi},
  pdfkeywords={identifiability, finite mixtures, multivariate logistic distributions}
}

\newtheorem{theorem}{Theorem}[section]
\newtheorem{proposition}[theorem]{Proposition}
\newtheorem{lemma}[theorem]{Lemma}
\newtheorem{corollary}[theorem]{Corollary}
\theoremstyle{remark}

\newcommand{\R}{\mathbb R}
\newcommand{\C}{\mathbb C}
\newcommand{\dd}{\mathrm d}
\newcommand{\CDF}{F_{u,b,\alpha}}

\title[Identifiability of multivariate logistic mixtures]{Finite and compactly supported mixtures of multivariate logistic laws}
\author{Ziqiang Shi}
\date{}

\begin{document}
\raggedbottom

\begin{abstract}
We prove the conjecture of Shi, Zheng and Han on identifiability of finite multivariate logistic mixtures with component-specific coordinate scales. The result extends to a free positive shape parameter. At the same time, we classify all finite linear relations among parameter derivatives of arbitrary order. Every such relation is generated by a differential identity that shifts shape by one at fixed location and scale. In particular, the nullity of the first-order mixture parametrization equals the number of adjacent shape pairs at coincident location and scale. For compactly supported location and shape mixing over finitely many scale vectors, we give an exact equivalence criterion. It separates scale vectors and reduces shape modulo integers by a radial differential operator on the mixing measures. On this class, arbitrary mixing is identifiable precisely when the allowed shape set contains no two distinct elements that differ by an integer. The proofs use complex zeros of exponential denominators, characteristic-function decay, and the uniqueness of Laplace transforms.
\end{abstract}

\maketitle

\section{Introduction}

The multivariate logistic distribution of Malik and Abraham \cite{MA} has joint cumulative distribution function
\begin{equation}\label{eq:seed}
L(x;\mu,\sigma)
  =\left(1+\sum_{j=1}^d
        \exp\bigl(-(x_j-\mu_j)/\sigma_j\bigr)\right)^{-1},
\qquad \mu\in\R^d,\quad \sigma\in(0,\infty)^d .
\end{equation}
Shi, Zheng and Han \cite[Section 2.2]{SZH} establish finite-mixture identifiability in dimension one and treat a common scale vector in higher dimensions. They ask whether a finite mixing law is identifiable when each atom has its own location and scale vector. In higher dimensions, univariate marginals specify separate weighted coordinate lists. The joint law must also determine how these lists are coupled within each atom.

We answer the question and study how far its conclusion extends. Put \(b_j=1/\sigma_j\), \(u_j=\mu_j/\sigma_j\), and let the power in \eqref{eq:seed} be a positive parameter \(\alpha\). For \((u,b,\alpha)\in\R^d\times(0,\infty)^d\times(0,\infty)\), define
\begin{equation}\label{eq:family}
\CDF(x)=D_{u,b}(x)^{-\alpha},
\qquad D_{u,b}(x)=1+\sum_{j=1}^d e^{u_j-b_j x_j}.
\end{equation}
To see that it consists of distribution functions, take independent \(T\sim\mathrm{Gamma}(\alpha,1)\) and \(E_j\sim\mathrm{Exp}(1)\), using the rate convention for gamma laws, and set
\begin{equation}\label{eq:gamma}
X_j=b_j^{-1}(u_j+\log T-\log E_j),\qquad 1\le j\le d.
\end{equation}
The conditional probability of the lower orthant at \(x\) is
\(\exp(-T\sum_j e^{u_j-b_jx_j})\). Averaging gives \eqref{eq:family}. Equivalently, \(e^{u_j-b_jX_j}=E_j/T\) are positive variables with joint survival function \((1+\sum_j y_j)^{-\alpha}\) at \(y\in(0,\infty)^d\). This is the shared gamma environment construction of multivariate lifetime laws \cite{LS}.

We prove three results. First, \eqref{eq:family} is linearly independent on every finite set of distinct parameter triples (Theorem~\ref{thm:finite}). Linear independence is the finite identifiability criterion of Yakowitz and Spragins \cite{YS}. Second, the same kernels satisfy an explicit classification of all finite linear relations among their parameter derivatives (Theorem~\ref{thm:jets}). Linear independence of such derivatives underlies strong identifiability in finite-mixture theory \cite{HN}. In this family, integral shape differences at a common \((u,b)\) account for all failures of derivative independence. Corollary~\ref{cor:rank} calculates the exact first-order rank loss. Third, when the scale variable takes finitely many values, we classify all equalities between mixtures whose location and shape laws have compact support (Theorem~\ref{thm:compact}). This includes continuously distributed shapes.

At a fixed scale, changing variables \(y_j=e^{-b_jx_j}\) turns \eqref{eq:family} into the kernel \((1+e^u\cdot y)^{-\alpha}\). On each positive ray this gives a generalized Stieltjes transform. Fixed-order inversion and the relation between different orders are classical \cite{KP}. The issue here is the injectivity of a superposition with a variable order and compact support in the location variable. Our criterion identifies exactly which such superpositions vanish and how the relations lift to location space. Separation of different scale vectors is performed before taking this reduction.

For a finite signed Borel measure \(G\) on the parameter space, write
\begin{equation}\label{eq:mixture}
\mathcal F G(x)=\int F_{u,b,\alpha}(x)\,\dd G(u,b,\alpha).
\end{equation}
We use signed measures because equality of two probability mixtures is equivalent to vanishing of their difference. The dimension \(d\ge1\) is arbitrary, and subsequent comparisons of scale vectors use the inverse scales \(b\).

\section{Finite mixtures and parameter derivatives}

\subsection{Isolating zeros on complex slices}

Write \(\theta=(u,b)\) and \(F_{\theta,\alpha}=F_{u,b,\alpha}\). Freeze \(x'=(x_2,\ldots,x_d)\) at real values and let \(z=x_1\) be complex. The denominator is
\[
D_\theta(z,x')=C_\theta(x')+a_1e^{-b_1z},
\quad a_j=e^{u_j},\quad
C_\theta(x')=1+\sum_{j=2}^d a_j e^{-b_jx_j}.
\]
Its simple zeros are
\begin{equation}\label{eq:zeros}
z_{\theta,n}(x')=\frac{\log(a_1/C_\theta(x'))+\pi i n}{b_1},
\qquad n\in 2\mathbb Z+1 .
\end{equation}
When \(d=1\) the frozen tuple is empty and \(C_\theta=1\).

\begin{lemma}\label{lem:private}
Let \(S\) be a nonempty finite set of distinct \(\theta\)'s. Choose \(\theta_*\in S\) with maximal first inverse scale \(b_{*,1}\). For \(x'\) in a nonempty open set of real slices, infinitely many zeros of \(D_{\theta_*}(\,\cdot\,,x')\) lie outside the zero sets of all other \(D_\theta(\,\cdot\,,x')\). The same infinite set of odd indices can be used for every slice in this open set, and can be chosen to contain \(1\).
\end{lemma}

\begin{proof}
Consider first a \(\theta\ne\theta_*\) with \(b_1=b_{*,1}\). If the real parts in \eqref{eq:zeros} agree identically in \(x'\), then \(C_\theta/a_1=C_{\theta_*}/a_{*,1}\). Sending all frozen coordinates to \(+\infty\) gives \(a_1=a_{*,1}\). Keeping one coordinate \(x_j\) fixed and sending the others to \(+\infty\) then gives \(a_je^{-b_jx_j}=a_{*,j}e^{-b_{*,j}x_j}\) for all \(x_j\). Thus \(\theta=\theta_*\). The real-analytic identity theorem therefore allows us to exclude a closed set with empty interior for each of the finitely many ties. For \(d=1\), distinctness already guarantees separation of real parts in a tie.

For \(b_1<b_{*,1}\), equality of imaginary parts requires \(n b_1/b_{*,1}\) to be an odd integer. An irrational ratio gives no such \(n\). For a rational ratio in lowest terms, its denominator is an integer \(q\ge2\) that must divide \(n\). Take \(Q\ge1\) to be a common multiple of these denominators, with \(Q=1\) if the list is empty. The indices \(n=1+2Qk\), \(k\ge0\), avoid every such coincidence.
\end{proof}

\begin{theorem}\label{thm:finite}
For every finite collection of distinct triples \((u_i,b_i,\alpha_i)\), the functions \(F_{u_i,b_i,\alpha_i}\) are linearly independent over \(\C\). Consequently \(\mathcal F\) is injective on finitely supported mixing laws. At \(\alpha=1\) this answers the open problem of Shi, Zheng and Han for every \(d>1\).
\end{theorem}

\begin{proof}
Suppose that a relation has nonzero coefficients and discard its zero coefficients. Apply Lemma~\ref{lem:private} to the distinct \((u_i,b_i)\) occurring in the relation. Freeze a slice in its open set and fix a unshared zero \(z_0\) for the selected \(\theta_*\). Each summand is holomorphic along paths in the plane avoiding the discrete union of zeros, by continuation from the branches \(D_\theta^{-\alpha}\) chosen on the real axis. Continue the relation along such a path to a punctured sector near \(z_0\). Functions with other \(\theta\)'s extend holomorphically through \(z_0\). The local coordinate \(w=D_{\theta_*}(z,x')\) has a simple zero at \(z_0\). Among summands at \(\theta_*\), take the largest shape \(\alpha_*\) with nonzero coefficient. Multiply by \(w^{\alpha_*}\) on the chosen branch and let \(w\) tend to zero along a ray in the sector. The largest-shape term tends to its coefficient and every other term tends to zero. This is a contradiction. The change of variables leading to \eqref{eq:family} is bijective at \(\alpha=1\).
\end{proof}

\subsection{All relations among parameter derivatives}

Let \(\partial_\theta^\gamma\) refer to the variables \((u,b)\) in this order and put
\[
E=\sum_{j=1}^d\partial_{u_j},\qquad
P_n(\alpha,z)=\frac{(\alpha+z)_n}{(\alpha)_n},\qquad
(w)_n=\prod_{k=0}^{n-1}(w+k),\quad (w)_0=1.
\]
Direct differentiation gives
\begin{equation}\label{eq:first-shift}
 E F_{\theta,\alpha}
 =-\alpha(D_\theta-1)D_\theta^{-\alpha-1}
 =\alpha(F_{\theta,\alpha+1}-F_{\theta,\alpha}).
\end{equation}
Iterating gives the shift identity
\begin{equation}\label{eq:shift}
F_{\theta,\alpha+n}=P_n(\alpha,E)F_{\theta,\alpha},\qquad n\ge0 .
\end{equation}

A parameter jet here is an individual mixed derivative
\(\partial_\theta^\gamma\partial_\alpha^qF_{\theta,\alpha}\) evaluated at specified parameter values. For a finite expression in jets, group its shapes at each \(\theta\) by \(\alpha-\alpha'\in\mathbb Z\). In each group retain the smallest shape \(\beta\) occurring in the expression. Rewrite a jet at \(\beta+n\) by differentiating the right side of \eqref{eq:shift} in \((\theta,\alpha)\) and setting \(\alpha=\beta\). We call the resulting expression, with coefficients of identical jets collected, the reduced expression.

\begin{theorem}\label{thm:jets}
A finite linear combination of parameter jets of \eqref{eq:family} vanishes identically if and only if all coefficients in its reduced expression vanish. In particular, when no two distinct shapes at the same \(\theta\) differ by an integer, all parameter jets of any finite orders are linearly independent. In general every relation is a linear combination of differentiated shift identities.
\end{theorem}

\begin{proof}
The rewrite preserves functions, so it suffices to prove independence for a finite expression whose shapes at each \(\theta\) are distinct modulo integers. Suppose that such an expression vanishes and has nonzero coefficients. As before take the active \(\theta_*\) with maximal first inverse scale and use the open family of slices and unshared zeros from Lemma~\ref{lem:private}. For the rest of this proof \(D\) denotes \(D_{\theta_*}\), and put
\[
v_j=e^{u_{*,j}-b_{*,j}x_j},\qquad w_j=-x_jv_j .
\]
These are the \(2d\) entries of \(\nabla_\theta D\). In the term of maximal pole order produced by \(r=|\gamma|\) derivatives in \(\theta\), each differentiation hits the power of \(D\). Thus
\begin{equation}\label{eq:leading}
\partial_\theta^\gamma D^{-\alpha}
 = (-1)^r(\alpha)_r D^{-\alpha-r} (v,w)^\gamma
    +\sum_{\ell<r} D^{-\alpha-\ell} H_{\ell}(x,\alpha),
\end{equation}
where the \(H_\ell\) are holomorphic in \(z=x_1\) on a slice and polynomial in \(\alpha\). This follows by induction using the product and chain rules. Differentiation \(q\) times in \(\alpha\) multiplies the leading term by \((-\log D)^q\) at the highest log power, with lower log powers if a derivative hits the coefficient.

Among the active jets at \(\theta_*\), choose the maximal \(\alpha+r\). Its shape \(\alpha\) and order \(r\) are unique because different shapes at this \(\theta_*\) have nonintegral differences. For this pair, take the largest active \(q\). At each selected unshared zero continue the relation as in Theorem~\ref{thm:finite}. Divide by \(D^{-\alpha-r}(\log D)^q\) and approach the zero on a ray in the local \(D\)-coordinate. Other \(\theta\)'s are holomorphic there, and all smaller singular powers or lower log powers disappear in the limit. The result, after dividing by \((-1)^{r+q}(\alpha)_r\), is
\begin{equation}\label{eq:polyzero}
 P(v,w)=0,\qquad P(v,w)=\sum_{|\gamma|=r} c_{\gamma,q}(v,w)^\gamma ,
\end{equation}
where \(c_{\gamma,q}\) are the original coefficients at the selected \((\theta_*,\alpha,r,q)\), and the entries are evaluated at the zero. The same branch of \(\log D\) is used for all jets at the zero, as it is on the real axis. In particular, the common branch multiplier cancels in \eqref{eq:polyzero}.

We show that \eqref{eq:polyzero} forces \(P\) to be zero. At the selected zeros,
\(v_1=-1-\sum_{j=2}^d v_j\). For each fixed real \(x'\) in the open family, \(w_1=-z_{\theta_*,n}(x')v_1\) takes infinitely many distinct values, while \(v,w_2,\ldots,w_d\) are fixed. Thus \(w_1\) can be replaced by an arbitrary complex variable in \eqref{eq:polyzero}. For \(j\ge2\) write \(v_j=e^{s_j}\), so that
\[
w_j=b_{*,j}^{-1}e^{s_j}(s_j-u_{*,j}).
\]
With \(v_1=-1-\sum_{j\ge2} e^{s_j}\) and a fixed arbitrary \(w_1\), the substituted polynomial is an entire function of \(s_2,\ldots,s_d\). It vanishes on a real open set and hence vanishes identically, by the one-variable identity theorem successively in each variable. At each real \(s'\) in that open set we may now replace \(s_j\) by \(s_j+2\pi i k_j\), \(k_j\in\mathbb Z\). This leaves \(v\) unchanged and translates \(w_j\) by \(2\pi i k_j v_j/b_{*,j}\). A polynomial vanishing on the resulting product of infinite sets is identically zero as a polynomial in \(w_2,\ldots,w_d\). Thus, after the affine substitution for \(v_1\), its coefficients as polynomials in \(w\) vanish on an open set in the real \(v_2,\ldots,v_d\) and are identically zero. For \(d=1\) the argument stops with \(v_1=-1\) and arbitrary \(w_1\). In both cases \(P\) vanishes on the full complex hyperplane \(\sum v_j=-1\), for arbitrary \(w\). Homogeneity then makes it vanish when \(\sum v_j\ne0\), by scaling \((v,w)\) to that hyperplane, and hence identically. This contradicts the active coefficient choice in \eqref{eq:polyzero}.
\end{proof}

\subsection{The rank of the first derivative}

\begin{corollary}\label{cor:rank}
On any finite set of distinct \((\theta,\alpha)\), every relation involving just the kernels and their first derivatives is a linear combination of \eqref{eq:first-shift} for consecutive shapes \(\alpha,\alpha+1\) present at the same \(\theta\). These relations are independent. For a finite mixture with positive weights and distinct atoms, the differential of the mixture map in labelled simplex and component coordinates has nullity equal to the number of these pairs.
\end{corollary}

\begin{proof}
Work at one \(\theta\) and one residue class after the reduction in Theorem~\ref{thm:jets}. Let \(\beta\) be the smallest shape and \(N\subset\{0,1,\ldots\}\) the set of its offsets. Use \(E\) and \(2d-1\) independent complementary directions in \(\theta\) as a basis of first derivatives. In the reduced expression let the indeterminate \(z\) represent \(E\). For a first shape derivative at offset \(n\), the coefficient of the shape jet at \(\beta\), viewed as a polynomial in \(z\), is \(P_n(\beta,z)\). These polynomials have distinct degrees as \(n\) ranges over \(N\). Independence at the reduced shape therefore kills every coefficient of a shape derivative. For each complementary direction, its reduced jets have the same polynomials \(P_n(\beta,z)\) multiplying that direction, so their coefficients also vanish.

The remaining formal span is generated by \(P_n(\beta,z)\) and \(zP_n(\beta,z)\) for \(n\in N\). Since
\[
 zP_n(\beta,z)
   =(\beta+n)\bigl(P_{n+1}(\beta,z)-P_n(\beta,z)\bigr),
\]
its rank is \(|N\cup(N+1)|\), again by distinct degrees. Its nullity is \(|N\cap(N+1)|\). The relations \eqref{eq:first-shift} for these adjacent pairs are independent, since each contains a nonzero coefficient of the \(E\)-derivative at its lower shape, a derivative unique to that relation. This gives the full kernel by Theorem~\ref{thm:jets}.

In the differential of the mixture map, each component derivative is multiplied by its positive weight. This is an invertible rescaling of the corresponding coefficient coordinates. Every relation just found has weight coefficients of sum zero, so restricting to the tangent space of the simplex keeps the same nullity.
\end{proof}

\begin{proposition}\label{prop:local}
Fix a labelled finite mixture with positive weights and distinct components. For any compact observation box \(K\subset\R^d\) with nonempty interior, the mixture map has a locally Lipschitz inverse in the uniform norm on \(K\) and the Euclidean parameter norm if and only if there is no consecutive shape pair at a common \(\theta\).
\end{proposition}

\begin{proof}
All kernels and jets are real analytic in \(x\), so the differential into \(C(K)\) has the kernel specified by Corollary~\ref{cor:rank}. If it is injective, compactness of the unit sphere in the finite-dimensional tangent space gives \(\|D\Phi(p_0)v\|_{C(K)}\ge c\|v\|\) at the reference parameter \(p_0\), for some \(c>0\). The mixture map \(\Phi\) is continuously differentiable into \(C(K)\), by smoothness on a compact observation box. In a convex coordinate neighborhood where \(\|D\Phi(p)-D\Phi(p_0)\|<c/2\), integrate the differential along the segment joining \(p\) and \(p'\). This gives \(\|\Phi(p)-\Phi(p')\|_{C(K)}\ge (c/2)\|p-p'\|\). The atoms can be labelled uniquely in this neighborhood by disjoint neighborhoods of the reference triples. If a consecutive pair is present, choose a nonzero tangent vector \(v\) in the differential kernel. The curve \(p_0+tv\) in simplex coordinates remains admissible for small \(t\), and its mixture differs from \(\Phi(p_0)\) by \(O(t^2)\) in \(C(K)\) by Taylor's theorem. Its parameter distance is \(|t|\|v\|\), which precludes a Lipschitz inverse.
\end{proof}

\section{Compactly supported mixing over finitely many scales}

Throughout this section \(G\) is a finite signed measure supported on finitely many scale vectors \(b\), with compact support in \((u,\alpha)\in\R^d\times(0,\infty)\). Write \(G_b\) for its restriction to a given \(b\), viewed as a signed measure on the location and shape coordinates. Fix \(h>0\) no larger than the minimum shape on the support, and let \(I=[h,h+1)\). For every \(\alpha\) on the support write uniquely \(\alpha=\beta+n\) with \(\beta\in I\) and \(n\ge0\) integral. There is a common finite bound \(N_0\) on all \(n\). Let \(G_{b,n}\) be the pushforward of the corresponding strip of \(G_b\) by \((u,\alpha)\mapsto(u,\alpha-n)\).

For each \(b\), dominate the \(\beta\)-marginals of the total variations \(|G_{b,n}|\) by their sum \(\lambda_b\). Write
\[
 G_{b,n}(\dd u,\dd\beta)=\nu_{b,n,\beta}(\dd u)\,\lambda_b(\dd\beta)
\]
for signed disintegrations. Such disintegrations follow by disintegrating the positive and negative variations and absorbing their marginal densities into the kernels. We can take \(\|\nu_{b,n,\beta}\|_{\mathrm{TV}}\le1\) almost everywhere. For \(\lambda_b\)-almost every \(\beta\), define a compactly supported distribution \(\rho_{b,\beta}\) in \(u\) by
\begin{equation}\label{eq:rho}
 \langle\rho_{b,\beta},\varphi\rangle
   =\sum_{n=0}^{N_0}\int
       \bigl(P_n(\beta,E)\varphi\bigr)(u)\,\dd\nu_{b,n,\beta}(u),
 \qquad E=\sum_{j=1}^d\partial_{u_j}.
\end{equation}
This uses the transpose of the shift operator on the test function. The operator differentiates only in \(u\). The formula also applies to smooth functions defined in a neighborhood of the common compact location support. The order is at most \(N_0\), with a bound on the distribution norm uniform in \(\beta\) on that support, because \(\beta\in[h,h+1)\) and \(h>0\).

\begin{theorem}\label{thm:compact}
For \(G\) as above, \(\mathcal F G=0\) if and only if \(\rho_{b,\beta}=0\) for every scale vector \(b\) and \(\lambda_b\)-almost every \(\beta\in I\). Equivalently, equality of two compactly supported mixtures can be tested by applying \eqref{eq:rho} to their signed difference separately at each scale.
\end{theorem}

The proof first separates distinct scales and then establishes injectivity for compactly supported distributions mixed over the half-open interval \(I\). The half-open convention matters because the shape exponents of the resulting expansions must be disjoint.

\subsection{Separation of the scale vectors}

\begin{lemma}\label{lem:scales}
Suppose that \(\sum_b\mathcal F G_b=0\) for finitely many distinct scale vectors, with \(G_b\) as in Theorem~\ref{thm:compact}. Then \(\mathcal F G_b=0\) for each \(b\).
\end{lemma}

\begin{proof}
Choose \(A\ge\max\alpha\) on the support. If \(0<\alpha<A\), the beta--gamma identity gives
\(T_\alpha\stackrel{\mathrm d}=B T_A\), with \(T_A\sim\mathrm{Gamma}(A,1)\) independent of \(B\sim\mathrm{Beta}(\alpha,A-\alpha)\). This follows, for instance, from the change of variables from two independent gamma variables of shapes \(\alpha,A-\alpha\) to their sum and first proportion. Use \(B=1\) at \(\alpha=A\). In \eqref{eq:gamma}, this absorbs \(\log B\le0\) into the location vector. With \(c_j=1/b_j\), the mixture at \(b\) thus has signed distribution equal to the convolution of a fixed law at shape \(A\) with a signed finite location measure \(\eta_b\). This measure is obtained by averaging the law of \((c_j(u_j+\log B))_{j=1}^d\) against \(G_b\). In particular it is supported in a coordinatewise upper-bounded box of the form \(\prod_j(-\infty,M_j]\).

Use \(\widehat{\eta}(t)=\int e^{it\cdot m}\,\dd\eta(m)\) for the Fourier transform. By \eqref{eq:gamma}, the characteristic function of the fixed law with location \(u=0\) is
\begin{equation}\label{eq:fourier}
 \phi_b(t)=\frac{\Gamma(A+i c\cdot t)}{\Gamma(A)}
                  \prod_{j=1}^d\Gamma(1-i c_jt_j).
\end{equation}
Vanishing of the signed cumulative distribution function implies vanishing of the signed law, since lower orthants determine finite signed Borel measures. Thus
\begin{equation}\label{eq:fourier-sum}
 \sum_b \phi_b(t)\widehat\eta_b(t)=0,\qquad t\in\R^d.
\end{equation}

There is an open set \(V\subset(0,\infty)^d\) on which the numbers \(c\cdot v\) for the different \(b\)'s have a fixed strict order. Indeed, equalities for two distinct \(c\)'s are finitely many proper hyperplanes. Let \(b_0\) minimize \(c\cdot v\) on \(V\). For each \(v\in V\), Stirling's formula on vertical lines gives
\[
 |\phi_b(rv)|\sim C_b(v)|r|^{A+(d-1)/2}
             \exp(-\pi|r|\,c\cdot v),\qquad |r|\longrightarrow\infty,
\]
where \(C_b(v)>0\). This uses \(v_jc_j>0\) for all \(j\), so that \(|c\cdot v|=\sum_j c_jv_j\). The gamma function has no zeros. Divide \eqref{eq:fourier-sum} at \(t=rv\) by \(\phi_{b_0}(rv)\). Since each \(\widehat\eta_b\) is bounded by total variation, \(\widehat\eta_{b_0}(rv)\) decays exponentially in \(|r|\) for each \(v\in V\). If the sum has only one scale, it vanishes directly. The projection of \(\eta_{b_0}\) along \(v\) is supported on a half-line bounded above. Its exponentially decaying Fourier transform, by Fourier inversion, gives a continuous density which extends holomorphically to a strip about the real axis. The density vanishes on a real half-line by the support condition, so the identity theorem gives a zero projection.

To deduce \(\eta_{b_0}=0\), use its coordinatewise upper bound. The Laplace transform
\[
 L(z)=\int e^{z\cdot m}\,\dd\eta_{b_0}(m)
\]
is holomorphic when \(\operatorname{Re} z_j>0\) for every \(j\). The upper bound guarantees integrability, including after differentiation on compact subsets of this domain. The vanishing projections give \(L(v)=0\) for \(v\in V\). The identity theorem in each variable on a product of real intervals contained in \(V\) implies \(L=0\) in the entire domain. For fixed \(\varepsilon\in(0,\infty)^d\), the values \(L(\varepsilon+it)\) are the Fourier transform of the finite signed measure \(e^{\varepsilon\cdot m}\dd\eta_{b_0}(m)\). Uniqueness gives zero for this measure and hence for \(\eta_{b_0}\). Remove its term from \eqref{eq:fourier-sum} and apply the same argument to the next scale in the order on \(V\). Each \(\eta_b\) vanishes, so each \(\mathcal F G_b\) vanishes.
\end{proof}

\subsection{Injectivity on a half-open interval of shapes}

At a fixed \(b\), use \(y_j=e^{-b_jx_j}\), and write \(a(u)=(e^{u_1},\ldots,e^{u_d})\). By \eqref{eq:shift}, the mixture equals
\begin{equation}\label{eq:reduced-mixture}
 H(y)=\int_I
 \left\langle\rho_\beta,(1+a(u)\cdot y)^{-\beta}\right\rangle
 \,\dd\lambda(\beta),
 \qquad y\in(0,\infty)^d ,
\end{equation}
where \(b\) is suppressed in \(\rho_\beta\) and \(\lambda\).

\begin{lemma}\label{lem:halfopen}
If the expression \eqref{eq:reduced-mixture} vanishes for every positive \(y\), then \(\rho_\beta=0\) for \(\lambda\)-almost every \(\beta\in I\).
\end{lemma}

\begin{proof}
Fix \(v\in(0,\infty)^d\) and write \(A_v(u)=a(u)\cdot v\). It is bounded away from zero on a compact neighborhood of the common support. For sufficiently large \(t>0\) the binomial expansion gives
\begin{equation}\label{eq:tail}
 \left\langle\rho_\beta,(1+t A_v)^{-\beta}\right\rangle
  =\sum_{m=0}^\infty t^{-\beta-m}
       \frac{(-1)^m(\beta)_m}{m!}
       \left\langle\rho_\beta,A_v^{-\beta-m}\right\rangle .
\end{equation}
The expansion converges uniformly in the \(C^{N_0}\) norm on that neighborhood and uniformly in \(\beta\in I\). Indeed, derivatives of order at most \(N_0\) of \(A_v^{-\beta-m}\) are bounded there by \(C_v^{m+1}(1+m)^{N_0}\) for some \(C_v\). This follows by the chain rule from the lower bound for \(A_v\) and upper bounds on its derivatives. Also, \((\beta)_m/m!\le \max(1,h+1)^m\). These bounds justify termwise application of the distributions and integration against \(\lambda\).

Let \(\xi_{v,m}\) be the finite signed measure on \(I\) with density
\[
 \frac{(-1)^m(\beta)_m}{m!}
       \left\langle\rho_\beta,A_v^{-\beta-m}\right\rangle
\]
relative to \(\lambda\). Its total variation is bounded by a geometric sequence after enlarging its base to absorb polynomial factors. Let \(\Xi_v\) denote the locally finite measure obtained by translating each \(\xi_{v,m}\) by \(m\) and putting the translated measure on \(I+m\). These intervals are disjoint. By \eqref{eq:tail} and \(H(tv)=0\), the Laplace transform of \(\Xi_v\) vanishes for all sufficiently large real arguments \(s=\log t\). For large \(s_0\), the measure \(e^{-s_0 x}\dd\Xi_v(x)\) is finite and supported in \([h,\infty)\). Its Laplace transform is holomorphic in the right half-plane and vanishes for all sufficiently large real arguments. It therefore vanishes on the right half-plane, and Fourier uniqueness applied on any positive vertical line gives \(\Xi_v=0\). Since the intervals \(I+m\) are disjoint, \(\xi_{v,m}=0\) for each \(m\).

Use a countable dense set of positive directions \(v\) and intersect the resulting full-measure sets of shapes over \(v\) and \(m\). At any \(\beta\) in this intersection, the nonzero factors \((\beta)_m/m!\) give \(\langle\rho_\beta,A_v^{-\beta-m}\rangle=0\) for all these \(v,m\). By \eqref{eq:tail}, the function \(t\mapsto\langle\rho_\beta,(1+t A_v)^{-\beta}\rangle\) vanishes for large \(t\). It is real analytic on an open interval containing \([0,\infty)\). The denominator locally stays away from zero on the compact support, and the local power series converges in \(C^{N_0}\). It follows that the function vanishes near \(t=0\). Its Taylor coefficients give
\[
 \langle\rho_\beta,(a(u)\cdot v)^k\rangle=0,\qquad k=0,1,\ldots .
\]
For each \(k\) the left side is a polynomial in \(v\). Vanishing on the dense set of positive directions forces every coefficient to vanish. Thus the pushforward of \(\rho_\beta\) by the smooth diffeomorphism \(u\mapsto a(u)\) has all polynomial moments zero. This pushforward is a compactly supported distribution. Its Fourier transform is entire with all derivatives at zero equal to zero, since the derivatives give precisely the moments. Uniqueness of the Fourier transform on compactly supported distributions implies that the pushforward, and hence \(\rho_\beta\), is zero.
\end{proof}

\begin{proof}[Proof of Theorem~\ref{thm:compact}]
If \(\mathcal F G=0\), Lemma~\ref{lem:scales} gives vanishing at each \(b\). Apply Lemma~\ref{lem:halfopen} to \eqref{eq:reduced-mixture} at that scale. Conversely, vanishing of the reduced distributions makes \eqref{eq:reduced-mixture} vanish for every \(b\), so \(\mathcal F G=0\).
\end{proof}

\subsection{A sharp criterion for allowed shapes}

\begin{corollary}\label{cor:sharp}
Let \(S\subset(0,\infty)\) be Borel. On probability mixing measures with compact support in location and shape, finitely many scale vectors, and shape concentrated on \(S\), the map \(\mathcal F\) is injective if and only if no two distinct shapes in \(S\) differ by an integer. In the noninjective case there are distinct compactly supported mixing laws at one common scale and using only two allowed shapes.
\end{corollary}

\begin{proof}
Assume first that \(S\) has no two distinct shapes differing by an integer. For a signed difference \(G\), for every \(\beta\in I\) there is at most one \(n\ge0\) for which \(\beta+n\in S\). The disintegrations for the other offsets are zero for \(\lambda_b\)-almost every such \(\beta\). If the mixture vanishes, Theorem~\ref{thm:compact} gives, for the sole possible offset,
\[
 P_n(\beta,E)^*\nu_{b,n,\beta}=0.
\]
Here the star denotes the distributional transpose, \(\langle P_n^*\nu,\varphi\rangle=\langle\nu,P_n\varphi\rangle\). On the test function \(e^{i\xi\cdot u}\), the operator has eigenvalue \(P_n(\beta,i\sum_j\xi_j)\). Each factor \(\beta+k+i\sum_j\xi_j\) has positive real part, so the eigenvalue is nonzero for real \(\xi\). Fourier uniqueness gives \(\nu_{b,n,\beta}=0\). Thus \(G=0\).

For the converse, suppose \(\alpha,\alpha+n\in S\) for an integer \(n\ge1\). Fix one scale \(b\) and a nonzero nonnegative \(g\in C^\infty_c(\R^d)\). The signed measure
\[
 \Delta=g(u)\dd u\,\delta_{\alpha+n}(\dd\alpha')
       -\bigl[P_n(\alpha,-E)g\bigr](u)\dd u\,
          \delta_{\alpha}(\dd\alpha')
\]
on \((u,\alpha')\) has zero mixture by \eqref{eq:shift} and integration by parts. Its total mass is zero because \(P_n(\alpha,0)=1\), and it is nonzero because its restriction to shape \(\alpha+n\) is nonzero. Its positive and negative variations have the same positive mass. Normalizing these variations gives two different probability mixing laws with the asserted properties.
\end{proof}

For example, \(S=[\alpha_0,\alpha_0+1)\) gives identifiability for compact mixing with arbitrary distributions of shape in that range and any finite set of scales. For \(S=\{\alpha_0,\alpha_0+1\}\), the construction in Corollary~\ref{cor:sharp} uses \(P_1(\alpha_0,-E)g=g-\alpha_0^{-1}Eg\). This is a relation between compactly supported location measures. Theorem~\ref{thm:finite} excludes any relation between finite mixtures at these same two shapes.

\subsection{Failure without the location support restriction}

The next example keeps the shape fixed and uses only two scale vectors. It identifies a separate role for the compactness assumption.

\begin{proposition}\label{prop:noncompact}
For every \(\alpha>0\) and \(b\in(0,\infty)^d\), the single component
\(F_{0,b,\alpha}\) is also a location mixture at fixed inverse scale \(2b\) and shape \(\alpha\). The location mixing measure in this representation has unbounded support.
\end{proposition}

\begin{proof}
For \(G_s\sim\mathrm{Gamma}(s,1)\), the gamma duplication formula gives
\[
 \log G_s\ \stackrel{\mathrm d}=\ \log 2+
 \tfrac12(\log G_{s/2}+\log G_{(s+1)/2}),
\]
where the two variables on the right are independent. The identity follows by taking characteristic functions. The beta--gamma identity further allows \(G_{\alpha/2}\) to be represented as \(B U\) with \(B\sim\mathrm{Beta}(\alpha/2,\alpha/2)\) independent of \(U\sim\mathrm{Gamma}(\alpha,1)\). Use these representations independently for \(T\) and the \(E_j\)'s in \eqref{eq:gamma}. For the exponentials, the duplication formula uses shapes \(1/2\) and \(1\). The \(\log 2\) terms cancel, giving jointly in the coordinates
\[
 \log T-\log E_j\ \stackrel{\mathrm d}=\ \tfrac12
   \bigl(\log U-\log E_j' + R_j\bigr),\qquad
 R_j=\log B+\log V-\log W_j ,
\]
where \(V\sim\mathrm{Gamma}((\alpha+1)/2,1)\), \(W_j\sim\mathrm{Gamma}(1/2,1)\), and \(E_j'\sim\mathrm{Exp}(1)\). All variables \(U,B,V,W_j,E'_j\) are mutually independent, with \(U,B,V\) each shared across coordinates. Thus \(R\) is independent of the logistic vector \((\log U-\log E_j')_j\). Dividing by \(b_j\) shows that the left law in the proposition is the mixture of \(F_{R,2b,\alpha}\) against the law of \(R\). Each \(\log W_j\) has full real support and is independent of \(\log B+\log V\), so the location law has unbounded support.
\end{proof}

\section*{AI use disclosure}

The author used OpenAI Codex to search related literature, polish 
and revise the manuscript.

\end{document}